\documentclass{kms-j}

\issueinfo{}
  {}
  {}
  {}
\pagespan{1}{}

\usepackage{graphicx}

\usepackage{amsmath}
\usepackage{amsthm}
\usepackage{amssymb}
\allowdisplaybreaks

\newcommand{\NR}{\mathcal{N}_R}
\newcommand{\subgroup}{\leq}

\newcommand{\gen}[1]{\left\langle #1 \right\rangle}
\newcommand{\N}{{\mathbb N}}
\newcommand{\Z}{{\mathbb Z}}

\usepackage[shortlabels]{enumitem}

\theoremstyle{plain}
\newtheorem{theorem}{Theorem}[section]
\newtheorem{prop}[theorem]{Proposition}
\newtheorem{lemma}[theorem]{Lemma}

\newtheorem{cor}[theorem]{Corollary}

\theoremstyle{definition}
\newtheorem*{definition}{Definition}
\newtheorem{example}[theorem]{Example}

\theoremstyle{remark}

\begin{document}

\title[Semi-Direct Products of Nilpotent $R$-Powered Groups]
{Semi-Direct Products of Nilpotent $R$-Powered Groups}

\author[C.F. Ginster]{Carl Friedrich Ginster}
\address{Carl Friedrich Ginster \\ School of Mathematics \\ University of the Witwatersrand \\ Johannesburg, 2000, South Africa}
\email{carl.ginster@wits.ac.za}
\thanks{This work was financially supported by The University of the Witwatersrand Postgraduate Scholarship.}

\author[R. Kwashira]{Rugare Kwashira}
\address{Rugare Kwashira \\ School of Mathematics \\ University of the Witwatersrand \\ Johannesburg, 2000, South Africa}
\email{rugare.kwashira@wits.ac.za}

\author[J. Mba]{Jules Mba}
\address{Jules Mba \\ School of Economics  \\ university of johannesburg \\ Johannesburg, 2000, South Africa}
\email{jmba@uj.ac.za}

\begin{abstract}
Nilpotent $R$-powered groups (or $N_R$-groups) generalize nilpotent groups by allowing exponents from a binomial ring $R$. While many classical properties have been extended to this setting, the theory of semi-direct products has remained undeveloped. This paper fills that gap.

We first study the inner semi-direct product: for an $N_R$-group $G$ with an abelian normal $N_R$-subgroup $A$ and an $N_R$-subgroup $Q$, we show that the product set $AQ$ admits a natural $N_R$-group structure. The key technical insight is that expressions of the form $(ag)^\alpha g^{-\alpha}$ (for $a \in A$, $g \in G$, $\alpha \in R$) lie in $A$, enabling a well-defined $R$-exponentiation on the product.

For the external construction, a classical group action $\phi : Q \rightarrow \text{Aut}(A)$ is insufficient because it does not account for $R$-exponentiation. We introduce the notion of an $R$-action $(\phi, \theta_\phi)$, which encodes how exponents interact with the action. Using this, we construct the external semi-$N_R$-direct product $A \rtimes_{\phi, \theta_\phi}^R Q$ and verify all $N_R$-group axioms.

Our results lay the foundation for a systematic study of extensions and classification problems in the category of nilpotent $R$-powered groups.\\



\end{abstract}

\maketitle

\section{Introduction}

Nilpotent $R$-powered groups (briefly, $\NR$-groups) were introduced by P. Hall in \cite{EdmontonNotesOnNilpotentGroups-Pengitore2025}. Since then, many classical properties of nilpotent groups have been extended to the $\NR$ setting, including results on localization \cite{majewicz2012localization}, power-commutativity \cite{MajewiczZyman+2009+297+309}, and the Mislin genus \cite{CarlMaster}. However, a systematic treatment of inner and external semi-direct products for $\NR$-groups is still missing. The aim of this paper is to provide such a treatment.

We first recall the foundational material needed for our constructions: binomial rings, $\NR$-groups and their axioms, and nilpotent actions together with the nilpotency criterion for extensions.

For the inner semi-$\NR$-direct product, we work with an $\NR$-group $G$, an abelian normal $\NR$-subgroup $A$, and an $\NR$-subgroup $Q$. In Subsection~\ref{subsec: aq^n q^-n}, we analyze expressions of the form $(ag)^\alpha g^{-\alpha}$ and establish the key closure and multiplicativity properties needed for exponentiation in the product setting. Using these results, we define the inner semi-$\NR$-direct product and proves in Theorem~\ref{thm: inner semi-R-direct product} that this construction is again an $\NR$-group.

For the external semi-$\NR$-direct product, we show that the classical datum of a group action $\varphi: Q \to \operatorname{Aut}(A)$ is not sufficient in the $\NR$ context, because one must also take into account the compatibility with $R$-exponentiation. This motivates the definition of an $R$-action $(\varphi, \theta_\varphi)$. In Subsection~\ref{subsec: external semi-R-direct product}, we then define the external semi-$\NR$-direct product $A \rtimes^R_{\varphi, \theta_\varphi} Q$ and prove in Theorem~\ref{thm: external semi-R-direct product} that it is an $\NR$-group.

\subsection{Motivation and First Examples}

Before developing the general theory, we illustrate why the classical semi-direct product construction fails for $N_R$-groups and what additional structure is needed.

\begin{example}[The Classical Case $R = \mathbb{Z}$]
	When $R = \mathbb{Z}$ with the usual binomial coefficients $\binom{r}{n} = \frac{r(r-1)\cdots(r-n+1)}{n!}$, an $N_{\mathbb{Z}}$-group is simply a nilpotent group. Indeed, for any integer $n \in \mathbb{Z}$, $g^n$ is the usual power. In this case, our constructions reduce to the classical inner and outer semi-direct products. The reader may keep this case in mind as a familiar guiding example.
\end{example}

\begin{example}
	Consider the semi-direct product of nilpotent groups $C$ and $D$ by some group action $\varphi$. Firstly, not all semi-direct products of nilpotent groups are nilpotent. For example, $S_{3}\cong C_{3}\rtimes C_{2}$, where $C_{2}$ acts on $C_{3}$ by inversion, is a semidirect product of two nilpotent groups which is not nilpotent. Thus, the requirement for the action to act nilpotently is necessary to ensure that the semi-direct product of two nilpotent groups is nilpotent.

	Furthermore, the natural-looking exponentiation $(a,q)^\alpha = (\varphi(q^\alpha)(a^\alpha), q^\alpha)$ fails to hold. For example, if our group action is conjugation, then $(a,q)^2 = (aqaq^{-1}, q^2) \neq (q^2a^2q^{-2},q^2)$. Thus, it is somewhat more complicated to define the external semi-direct product of two $N_R$-groups. We will need to introduce the notion of an $R$-action, which is a group action $\varphi: Q \to \operatorname{Aut}(A)$ together with a map $\theta_\varphi: R \to \operatorname{Aut}(A)$ that encodes how the $R$-exponentiation interacts with the action.
\end{example}

\section{Some preliminaries}

In this section, we review some basic facts for nilpotent $R$-powered groups, following \cite{majewicz2012localization} and
\cite{TheTheoryOfNilpotentGroups-ClementMajewiczZyman2017}. Furthermore, we also review the notion of nilpotent action, following \cite{schafer1995extensionOfNilpotent}.

\subsection{Nilpotent $R$-powered groups}

We recall nilpotent $R$-powered groups ($\NR$-groups), together with the notions of $\NR$-subgroups and normal $\NR$-subgroups. However, we first recall what a binomial ring is, since the definition of $\NR$-groups requires the underlying ring $R$ to be a binomial ring.

 \begin{definition}[Binomial Ring]\label{def: binomial ring}
        A commutative ring $R$ with unity and of characteristic $0$ is called a binomial ring if for every element $r \in R$ and every positive integer $n$, there exists an element $\binom{r}{n} \in R$ called the binomial coefficient such that
		$$n!\binom{r}{n} =  r(r-1)(r-2) \cdots (r-n+1).$$
    \end{definition}

	One can think of the binomial coefficient $\displaystyle{\binom{r}{n}}$ as a generalization of the classical binomial coefficient $\displaystyle{\binom{m}{n}}$ for integers $m$ and $n$. In particular, with a slight abuse of notation, we have $$\binom{r}{n} =  \frac{r(r-1)(r-2) \cdots (r-n+1)}{n!}.$$

	Our formulation of the definition below is adapted from \cite[Definition~1.2]{majewicz2012localization}.

  \begin{definition}[$\NR$-group]\label{def: NR-group}
  A group $G$ is called a nilpotent $R$-powered group ($\NR$-group) if:
  \begin{enumerate}
    \item[$(i)$] $G$ is nilpotent,
    \item[$(ii)$] For any $g \in G$ and $\alpha \in R$, there exists a unique element $g^\alpha \in G$ that satisfies the following axioms for all $g, h \in G$ and $\alpha, \beta \in R$:
      \begin{enumerate}[label=(N\arabic*)]
        \item \label{label: g^1 = 1 (N1)} $g^1 = g$,
        \item \label{label: (g^alpha)^beta = g^alphabeta (N2)} $(g^\alpha)^\beta = g^{\alpha \beta}$,
        \item \label{label: g^alpha g^beta = g^alpha + beta (N3)} $g^\alpha g^\beta = g^{\alpha + \beta}$,
        \item \label{label: hg^alpha h^-1 = (hgh^-1)^alpha (N4)}$h g^\alpha h^{-1} = (hgh^{-1})^\alpha$, and
        \item \label{label: Hall-Petresco Axiom (N5)} for any subset $\{g_1, g_2, \ldots, g_n\}$ of elements in $G$, the product $g_1^{\alpha} g_2^{\alpha} \cdots g_n^{\alpha}$ can be expressed in terms of the Hall-Petresco words $\tau_i(g_1, \ldots, g_n)$ for $i = 1, 2, \ldots, k$, where $k$ is the nilpotency class of $\gen{g_1, \ldots, g_n}$, as:
        $$g_1^{\alpha} g_2^{\alpha} \ldots g_n^{\alpha} = \tau_1(g_1, \ldots, g_n)^\alpha \tau_2(g_1, \ldots, g_n)^{\binom{\alpha}{2}} \cdots \tau_k(g_1, \ldots, g_n)^{\binom{\alpha}{k}}.$$  
      \end{enumerate}
  \end{enumerate} 
\end{definition}

  Axiom~\ref{label: Hall-Petresco Axiom (N5)} is known as the Hall-Petresco Axiom, and the elements $\tau_i(g_1, \ldots, g_n)$ are called the Hall-Petresco words. For brevity, we will write $\tau_i(\overline{g})$ to denote $\tau_i(g_1, \ldots, g_n)$.

  A subgroup (normal subgroup) is called an $\NR$-subgroup (or normal $\NR$-subgroup) if it is closed under $R$-exponentiation.

\subsection{Nilpotent Action}

For our discussion on inner and external direct products, we define a nilpotent group action $\varphi: D \to \operatorname{Aut}(N)$ between two groups $D$ and $N$. We adapted the following definition from \cite{schafer1995extensionOfNilpotent}. 

	\begin{definition}[Acting Nilpotently]
		Let $N$ and $D$ be groups, and let $\varphi: D \to \operatorname{Aut}(N)$ be a group homomorphism. We say that $\varphi$ acts nilpotently on $N$ if there exists an integer $i \in \mathbb{N}$ such that $\Gamma_i^\varphi(N) = {1}$, where
		\begin{enumerate}[(i)]
			\item $\Gamma_1^\varphi(N) = N$, 
			\item $\Gamma_i^\varphi(N) = \kappa(\Gamma_{i-1}^\varphi(N))$ for $i > 1$
		\end{enumerate}
		with $\kappa(M) = \langle [N, M] \cup \{ \varphi(d)(m)m^{-1} : d \in D,\, m \in M \} \rangle$.
	\end{definition}

    We now state a theorem that characterizes when an extension of two groups is nilpotent. The proof can be found in \cite[Theorem 1]{schafer1995extensionOfNilpotent}.

    \begin{theorem}\label{thm: nilpotent extension of groups}
		Let $1 \to N \xrightarrow{i} C \xrightarrow{\pi} D \to 1$ be an extension of a group $D$ by a group $N$. Then, $C$ is nilpotent if and only if $D$ is nilpotent and there exists a group homomorphism $\varphi: D \to \operatorname{Aut}(N)$ that acts nilpotently on $N$.
	\end{theorem}

    \begin{cor}\label{cor: nilpotent external semi-direct product}
		Let $N$ be a group, $D$ a nilpotent group, and $\varphi: D \to \operatorname{Aut}(N)$ a group homomorphism that acts nilpotently. Then, the external semi-direct product $N \rtimes_\varphi D$ is nilpotent.
	\end{cor}
	\begin{proof}
		Let $C = N \rtimes_\varphi D$ be the external semi-direct product of $N$ and $D$. We can view $C$ as the set of pairs $(n, d)$ where $n \in N$ and $d \in D$, with the group operation defined by $(n_1, d_1)(n_2, d_2) = (n_1 \varphi(d_1)(n_2), d_1 d_2)$. Define the group homomorphism $i: N \to N \rtimes_\varphi D$ by $i(n) = (n, 1)$ for all $n \in N$, and the group homomorphism $\pi: N \rtimes_\varphi D \to D$ by $\pi((n, d)) = d$ for all $(n, d) \in N \rtimes_\varphi D$.
		We have, 
        \begin{align*}
        \operatorname{Im}(i) &= \{i(n) : n \in N\}\\
        & = \{(n,1) : n \in N\}\\
        &= \{(n,d) \in N \rtimes_\varphi D : d = 1\}\\
        &= \{(n,d) \in N \rtimes_\varphi D : \pi((n,d)) = 1\}\\
        & = \operatorname{Ker}(\pi).
        \end{align*}

		Furthermore, $i$ is injective, since if $i(n_1) = i(n_2)$, so $(n_1, 1) = (n_2, 1)$, which implies that $n_1 = n_2$. Also, $\pi$ is surjective, since for any $d \in D$, the pair $(1, d) \in N \rtimes_\varphi D$ is in the domain of $\pi$ and $\pi((1, d)) = d$. Therefore, we have an exact sequence $1 \to N \xrightarrow{i} C \xrightarrow{\pi} D \to 1$. By Theorem~\ref{thm: nilpotent extension of groups}, $C = N \rtimes_\varphi D$ is nilpotent if and only if $D$ is nilpotent and there exists $\varphi$ acts nilpotently on $N$. Since $D$ is nilpotent and $\varphi$ acts nilpotently on $N$, we conclude that $C = N \rtimes_\varphi D$ is nilpotent.
	\end{proof}

\section{Inner Semi-$\NR$-Direct Product}

In this section, we generalize the inner semi-direct product to $\NR$-groups. Let $G$ be an $\NR$-group, and let $A$ and $Q$ be $\NR$-subgroups of $G$, with $A$ being abelian and normal. We begin by proving, in Subsection~\ref{subsec: aq^n q^-n}, that the $R$-exponentiation of the form $(ag)^\alpha g^{-\alpha}$, where $a \in A$, $g \in G$, and $\alpha \in R$, is an element of $A$. Furthermore, we show that for any $a, b \in A$, $g \in G$, and $\alpha \in R$, the equality 
	\[
	(abg)^\alpha g^{-\alpha} = (ag)^\alpha g^{-\alpha} (bg)^\alpha g^{-\alpha}
	\]
	holds.

	Next, in Subsection~\ref{subsec: inner semi-R-direct products of NR-groups}, we define the inner semi-$\NR$-direct product of $A$ and $Q$ using the $R$-exponentiation introduced in Subsection~\ref{subsec: aq^n q^-n}, and we prove that this construction forms an $\NR$-group.

    \subsection{The $R$-exponentiation $(ag)^\alpha g^{-\alpha}$}\label{subsec: aq^n q^-n}

	We begin by proving that the $R$-exponentiation of the form $(ag)^\alpha g^{-\alpha}$, where $a \in A$, $g \in G$, and $\alpha \in R$, is an element of $A$. We begin by first presenting the following lemma, which states that the $R$-exponentiation $(ag)^n g^{-n}$ can be expressed as a product of conjugates of $a$ by powers of $g$ for any natural number $n \in \N$.

    \begin{lemma}\label{lem: aq^n q^{-n} = product of q^i a q^{-i}}
		Let $G$ be an $\NR$-group, and let $A$ be a normal $\NR$-subgroup of $G$. Then, for any $a \in A$, $g \in G$, and $n \in \N$, we have:
        \[
        \displaystyle{(ag)^n g^{-n} = \prod_{i = 0}^{n-1} g^{i} a g^{-i}}.
        \]
	\end{lemma}
	\begin{proof}
		Let $a\in A$ and $g\in G$.

		We will prove $\displaystyle{(ag)^n g^{-n} = \prod_{i = 0}^{n-1} g^{i} a g^{-i}}$ by induction on $n$.
        For $n = 1$, we have $(ag)^1 g^{-1} = agg^{-1} = a$. Also, $\displaystyle{\prod_{i = 0}^{0} g^{i} a g^{-i} = g^{0} a g^{0} = a}$. Hence, the base case holds.
        Assume that the result holds for $n = k$, that is, $\displaystyle{(ag)^k g^{-k} = \prod_{i = 0}^{k-1} g^{i} a g^{-i}}$. 
		Observe that:
		\begin{align*}
			\prod_{i=0}^{k} g^{i} a g^{-i} &= \left(\prod_{i = 0}^{k-1} g^{i} a g^{-i}\right) g^{k} a g^{-k}\\
			&= \left((ag)^k g^{-k}\right) (g^{k} a g^{-k})\\
			&= (ag)^k g^{-k} g^{k} a g^{-k}\\
			&= (ag)^k a g^{-k}\\
			&= (ag)^k a(g g^{-1}) g^{-k}\\
			&= (ag)^k (ag) g^{-1} g^{-k}\\
			&= (ag)^{k+1} g^{-(k+1)}.
			\end{align*}
		Thus, By mathematical induction, $$\displaystyle{(ag)^n g^{-n} = \prod_{i = 0}^{n-1} g^{i} a g^{-i}}$$ holds true for all $n \in \N$,
	\end{proof}

	\begin{cor}\label{cor: aq^n q^{-n} in A}
		Let $G$ be an $\NR$-group, and let $A$ be a normal $\NR$-subgroup of $G$. Then, for any $a \in A$, $g \in G$, and $n \in \N$, we have $(ag)^n g^{-n} \in A$. 
	\end{cor}
	\begin{proof}
		Let $a \in A$ and $g \in G$.
		
		By Lemma \ref{lem: aq^n q^{-n} = product of q^i a q^{-i}}, $\displaystyle{(ag)^n g^{-n} = \prod_{i = 0}^{n-1} g^{i} a g^{-i}}$ and $g^{i} a g^{-i} \in A$ for all $i = 0, \cdots, n-1$, since $A$ is a normal $\NR$-subgroup of $G$. By the closure of $A$, we have $\displaystyle{\prod_{i = 0}^{n-1} g^{i} a g^{-i} \in A}$. Thus, $(ag)^n g^{-n} \in A$.
	\end{proof}

    Next, we show the Hall-Petresco words $\tau_i(ag, g^{-1})$ are also elements of $A$ for $i = 1, 2, \dots, k$, where $k$ is the nilpotency class of $\gen{ag, g^{-1}}$. This, allows us to conclude in Proposition \ref{prop: (aq)^alpha q^-alpha in A} that the $R$-exponentiation $(ag)^\alpha g^{-\alpha}$ is an element of $A$ for any $a \in A$, $g \in G$, and $\alpha \in R$.

    \begin{lemma}\label{lem: tau_i(aq, q^{-1}) in A}
		Let $G$ be an $\NR$-group, and let $A$ be a normal $\NR$-subgroup of $G$. Then, for any $a \in A$ and $g \in G$, we have $\tau_i(ag, g^{-1}) \in A$ for all $i =  2, \dots, k$, where $k$ is the nilpotency class of $\gen{ag, g^{-1}}$.
	\end{lemma}
	\begin{proof}
		Let $a \in A$, $g \in G$, $\alpha \in R$ and let $k$ be the nilpotency class of $\gen{ag, g^{-1}}$. By the Hall-Petresco Axiom ($N5$) (Definition \ref{def: NR-group}),
		\begin{equation}\label{eq: agalpha g-alpha}
            (ag)^\alpha g^{-\alpha} = (ag)^\alpha (g^{-1})^\alpha = (agg^{-1})^\alpha \tau_2(ag, g^{-1})^{\binom{\alpha}{2}} \cdots \tau_k(ag, g^{-1})^{\binom{\alpha}{k}}\\
        \end{equation}

		The result is proved by induction on $k$. 

		For $k = 2$, setting $\alpha = 2$ in \eqref{eq: agalpha g-alpha} we have,
		\[
        (ag)^2 g^{-2} = (agg^{-1})^2 \tau_2(ag, g^{-1})^{\binom{2}{2}} = a^2 \tau_2(ag, g^{-1}).
        \]
        Rearranging we get $\tau_2(ag, g^{-1}) = a^{-2}(ag)^2 g^{-2}$. By Corollary \ref{cor: aq^n q^{-n} in A}, $(ag)^2 g^{-2} \in A$, so by the closure of $A$, we get $a^{-2}(ag)^2 g^{-2} \in A$. Thus $\tau_2(ag, g^{-1}) \in A$.

		Assume the inductive hypothesis, $\tau_i(ag, g^{-1}) \in A$ holds for all $i < j$.

		Consider the case when $i = j$. By \eqref{eq: agalpha g-alpha}, we have:
        \[
        (ag)^j g^{-j} = a^j \tau_2(ag, g^{-1})^{\binom{j}{2}} \cdots \tau_{j-1}(ag, g^{-1})^{\binom{j}{j-1}} \tau_j(ag, g^{-1}).
        \]
        Rearranging, we get:
        \[
        \tau_j(ag, g^{-1}) = \tau_{j-1}(ag, g^{-1})^{-\binom{j}{j-1}} \cdots \tau_2(ag, g^{-1})^{-\binom{j}{2}} a^{-j} (ag)^j g^{-j}.
        \]
        By the inductive hypothesis and the closure of $A$ under $R$-exponentiation, we get:
        \[
			\tau_{j-1}(ag, g^{-1})^{-\binom{j}{j-1}} \cdots \tau_2(ag, g^{-1})^{-\binom{j}{2}} a^{-j}\in A.
        \]
        By Corollary \ref{cor: aq^n q^{-n} in A}, $(ag)^j g^{-j} \in A$. Hence, $\tau_j(ag, g^{-1}) \in A$.

        Thus, by mathematical induction, $\tau_i(ag, g^{-1}) \in A$ for all $i = 2, \dots, k$.
	\end{proof}

    \begin{prop}\label{prop: (aq)^alpha q^-alpha in A}
		Let $G$ be an $\NR$-group, and let $A$ be a normal $\NR$-subgroup of $G$. Then, for any $a \in A$, $g \in G$ and $\alpha \in R$, we have $(ag)^\alpha g^{-\alpha} \in A$.
	\end{prop}
	\begin{proof}
		Let $a \in A$, $g \in G$ and $\alpha \in R$. The Hall-Petresco Axiom ($N5$) (Definition \ref{def: NR-group}) yields,
        \begin{equation*}
            (ag)^\alpha g^{-\alpha} = (agg^{-1})^\alpha \tau_2(ag, g^{-1})^{\binom{\alpha}{2}} \cdots \tau_k(ag, g^{-1})^{\binom{\alpha}{k}} = a^\alpha \tau_2(ag, g^{-1})^{\binom{\alpha}{2}} \cdots \tau_k(ag, g^{-1})^{\binom{\alpha}{k}}
        \end{equation*}
        where $k$ is the nilpotency class of $\gen{ag, g^{-1}}$.\\
        By Lemma \ref{lem: tau_i(aq, q^{-1}) in A}, we have $\tau_i(ag, g^{-1}) \in A$ for all $i =  2, \dots, k$. Since $A$ is closed under $R$-exponentiation, then $\tau_i(ag, g^{-1})^{\binom{\alpha}{i}} \in A$ for all $i =  2, \dots, k$. Hence, $(ag)^\alpha g^{-\alpha} = a^\alpha \tau_2(ag, g^{-1})^{\binom{\alpha}{2}} \cdots \tau_k(ag, g^{-1})^{\binom{\alpha}{k}} \in A$.
	\end{proof}

    In the remainder of this section, we will show that the following identity holds for any $a, b \in A$, $g \in G$, and $\alpha \in R$:
	\begin{equation*}
		(abg)^\alpha g^{-\alpha} = (ag)^\alpha g^{-\alpha} (bg)^\alpha g^{-\alpha}.
	\end{equation*}

    We proceed as follows: first, we show that the identity holds for natural numbers $n \in \N$. Secondly, we demonstrate that the Hall-Petresco words $\tau_i(ag, g^{-1}, bg, g^{-1})$ and $\tau_i(abg, g^{-1})$ are equal for all $i =  2, \dots, k_1$, where $k_1$ is the nilpotency class of $\langle abg, g^{-1} \rangle$. Finally, we show that the identity holds for all $\alpha \in R$. 

    \begin{lemma}\label{lem: aq^n q^-n bq^n q^-n = abq^n q^n for n in N}
		Let $G$ be an $\NR$-group, and let $A$ be an abelian normal $\NR$-subgroup of $G$. Then, for any $a,b \in A$, $g \in G$, and $n \in \N$,
		\[
		(ag)^n g^{-n} (bg)^n g^{-n} = (abg)^n g^{-n}.
		\]
	\end{lemma}
	\begin{proof}
		Let $a,b\in A$ and $g\in G$. We prove the result by induction on $n$. For $n = 1$, we have $(ag)g^{-1} (bg)g^{-1} = a(gg^{-1}) b(gg^{-1}) = ab = ab gg^{-1} = (abg)g^{-1}$. Therefore, the base case holds.

        Assume, as the induction hypothesis, that the statement holds for $n = j-1$, that is,
        \[
        (ag)^{j-1} g^{-(j-1)} (bg)^{j-1} g^{-(j-1)} = (abg)^{j-1} g^{-(j-1)}.
        \]

		Let $n = j$. Using the fact $(ag)^{j-1} g^{-(j-1)} \in A$ and $A$ is abelian, we have
        \begin{align*}
            (abg)^{j} g^{-j} &= (abg) (abg)^{j-1} g^{-(j-1)} g^{-1}\\
             &= (abg) \left[(abg)^{j-1} g^{-(j-1)}\right] g^{-1}\\
             &= (abg) \left[ (ag)^{j-1} g^{-(j-1)} (bg)^{j-1} g^{-(j-1)} \right] g^{-1}.
		\end{align*}
		Using the inductive hypothesis and the fact $g^{-1}bg, (ag)^{j-1} g^{-(j-1)} \in A$, we have 
		\begin{align*}
             (abg)^{j} g^{-j} &= (abg) \left[ (ag)^{j-1} g^{-(j-1)} (bg)^{j-1} g^{-(j-1)} \right] g^{-1}\\
			 &= a(gg^{-1})bg(ag)^{j-1} g^{-(j-1)} (bg)^{j-1} g^{-(j-1)} g^{-1}\\
             &= (ag)(g^{-1}bg)\left[(ag)^{j-1} g^{-(j-1)}\right] (bg)^{j-1} g^{-j} \\
             &= (ag)\left[(ag)^{j-1} g^{-(j-1)}\right] (g^{-1}bg) (bg)^{j-1} g^{-j}  \\
             &= (ag)(ag)^{j-1} g^{-(j-1)} g^{-1}(bg) (bg)^{j-1} g^{-j}\\
             &= (ag)^{j} g^{-j} (bg)^{j} g^{-j}.
        \end{align*}
        
        Therefore, by mathematical induction,
		\[
		(ag)^n g^{-n} (bg)^n g^{-n} = (abg)^n g^{-n}
		\]
		for all $n \in \N$.
	\end{proof}

    \begin{lemma}\label{lem: tau_i(aq, q^-1, bq, q^-1) = tau_i(abq, q^-1)}
		Let $G$ be an $\NR$-group, and let $A$ be an abelian normal $\NR$-subgroup of $G$. Then, for any $a,b \in A$ and $g \in G$, $$\tau_i(ag, g^{-1}, bg, g^{-1}) = \tau_i(abg, g^{-1})$$ for all $i = 2, \dots, k_1$, where $k_1$ is the nilpotency class of $\gen{abg, g^{-1}}$ and $$\tau_j(ag, g^{-1}, bg, g^{-1}) = 1$$ for all $k_1 < j \leq k_2$ where $k_2$ is the nilpotency class of $\gen{ag,bg,g^{-1}}$.
	\end{lemma}
	\begin{proof}
		Let $a,b\in A$ and $g\in G$. The Hall-Petresco Axiom ($N5$) (Definition \ref{def: NR-group}) yields, 
        \begin{eqnarray}\label{eq: abg g^-1}
            (abg)^\alpha g^{-\alpha} &= (abgg^{-1})^\alpha \tau_2(abg, g^{-1})^{\binom{\alpha}{2}} \cdots \tau_{k_1}(abg, g^{-1})^{\binom{\alpha}{k_1}} \nonumber \\
            &= (ab)^\alpha \tau_2(abg, g^{-1})^{\binom{\alpha}{2}} \cdots \tau_{k_1}(abg, g^{-1})^{\binom{\alpha}{k_1}}
        \end{eqnarray} and 
        \begin{eqnarray}\label{eq: ag g^-1 bg g^-1}
            (ag)^{\alpha}g^{-\alpha} (bg)^{\alpha} g^{-\alpha} &= (agg^{-1}bgg^{-1})^\alpha \tau_2(ag, g^{-1}, bg, g^{-1})^{\binom{\alpha}{2}} \cdots \tau_{k_2}(ag, g^{-1}, bg, g^{-1})^{\binom{\alpha}{k_2}} \nonumber \\
            &= (ab)^\alpha \tau_2(ag, g^{-1}, bg, g^{-1})^{\binom{\alpha}{2}} \cdots \tau_{k_2}(ag, g^{-1}, bg, g^{-1})^{\binom{\alpha}{k_2}}
        \end{eqnarray}
        where $k_1$ and $k_2$ are the nilpotency classes of $\gen{abg, g^{-1}}$ and $\gen{ag, bg, g^{-1}}$, respectively.

		 Since $abg = agg^{-1}bg = (ag) g^{-1} (bg)$, then $\gen{abg, g^{-1}} \subgroup \gen{ag, bg, g^{-1}}$. Therefore, $k_1 \leq k_2$. We proceed by induction on $n \leq k_1$.

        For $n = 2$, we begin by setting $\alpha = 2$ in \eqref{eq: abg g^-1} and \eqref{eq: ag g^-1 bg g^-1} to obtain:
        \[
        (abg)^2 g^{-2} = (ab)^2 \tau_2(abg, g^{-1}),
        \]
        and
        \[
        (ag)^2 g^{-2} (bg)^2 g^{-2} = (ab)^2 \tau_2(ag, g^{-1}, bg, g^{-1}).
        \]

        By Lemma \ref{lem: aq^n q^-n bq^n q^-n = abq^n q^n for n in N}, $(ag)^2 g^{-2} (bg)^2 g^{-2} = (abg)^2 g^{-2}$, so,
        \[
        (ab)^2 \tau_2(abg, g^{-1}) = (ab)^2 \tau_2(ag, g^{-1}, bg, g^{-1}).
        \]
        This gives $\tau_2(abg, g^{-1}) = \tau_2(ag, g^{-1}, bg, g^{-1})$. Hence, the base case holds.

		Assume that $\tau_j(abg, g^{-1}) = \tau_j(ag, g^{-1}, bg, g^{-1})$ holds for all $j < k_1$.

        It remains to consider the case $i = j+1$. By \eqref{eq: abg g^-1} and \eqref{eq: ag g^-1 bg g^-1}, we have:
        \[
            (abg)^{j+1} g^{-(j+1)} = (ab)^{j+1} \tau_2(abg, g^{-1})^{\binom{j+1}{2}} \cdots \tau_{j}(abg, g^{-1})^{\binom{j+1}{j}} \tau_{j+1}(abg, g^{-1})
        \] and
        \begin{align*}
			&(ag)^{j+1}g^{-(j+1)} (bg)^{j+1} g^{-(j+1)}\\ 
			&\qquad= (ab)^{j+1} \tau_2(ag, g^{-1}, bg, g^{-1})^{\binom{j+1}{2}} \cdots \tau_{j}(ag, g^{-1}, bg, g^{-1})^{\binom{j+1}{j}} \tau_{j+1}(ag, g^{-1}, bg, g^{-1}).
		\end{align*}
        
        By Lemma \ref{lem: aq^n q^-n bq^n q^-n = abq^n q^n for n in N}, we have $(abg)^{j+1} g^{-(j+1)} = (ag)^{j+1}g^{-(j+1)} (bg)^{j+1} g^{-(j+1)}$. Hence, 
        \begin{align*}
			&(ab)^{j+1} \tau_2(abg, g^{-1})^{\binom{j+1}{2}} \cdots \tau_{j}(abg, g^{-1})^{\binom{j+1}{j}} \tau_{j+1}(abg, g^{-1})\\
			&\quad \quad \quad= (ab)^{j+1} \tau_2(ag, g^{-1}, bg, g^{-1})^{\binom{j+1}{2}} \cdots \tau_{j}(ag, g^{-1}, bg, g^{-1})^{\binom{j+1}{j}} \tau_{j+1}(ag, g^{-1}, bg, g^{-1}).
		\end{align*}
        Using the inductive hypothesis, we conclude that $\tau_{j+1}(abg, g^{-1}) = \tau_{j+1}(ag, g^{-1}, bg, g^{-1})$.
       Thus the identity $\tau_i(ag, g^{-1}, bg, g^{-1}) = \tau_i(abg, g^{-1})$ holds for all $i = 2, \dots, k_1$ by induction.
        Now, we will show by induction that $\tau_j(ag, g^{-1}, bg, g^{-1}) = 1$ for all $k_1 < j \leq k_2$.

        Consider the base case when $j = k_1 + 1 < k_2$. Firstly, by \eqref{eq: abg g^-1}, \eqref{eq: ag g^-1 bg g^-1}, and the fact that $\tau_i(ag, g^{-1}, bg, g^{-1}) = \tau_i(abg, g^{-1})$ for all $i = 1, 2, \dots, k_1$, we have:
        \begin{align*}
            &(abg)^{k_1 + 1} g^{-(k_1 + 1)} \\
			&\quad= (ag)^{k_1 + 1} g^{-(k_1 + 1)} (bg)^{k_1 + 1} g^{-(k_1 + 1)}  \\
            &\quad= (ab)^{k_1 + 1} \tau_2(ag, g^{-1}, bg, g^{-1})^{\binom{k_1 + 1}{2}} \cdots \tau_{k_1}(ag, g^{-1}, bg, g^{-1})^{\binom{k_1 + 1}{k_1}} \tau_{k_1 + 1 }(ag, g^{-1}, bg, g^{-1})\\
            &\quad= (ab)^{k_1 + 1} \tau_2(abg, g^{-1})^{\binom{k_1 + 1}{2}} \cdots \tau_{k_1}(abg, g^{-1})^{\binom{k_1 + 1}{k_1}} \tau_{k_1 + 1 }(ag, g^{-1}, bg, g^{-1})\\
            &\quad= (abg)^{k_1 + 1} g^{-(k_1 + 1)} \tau_{k_1 + 1 }(ag, g^{-1}, bg, g^{-1}).
        \end{align*}
        So we must have that $\tau_{k_1 + 1 }(ag, g^{-1}, bg, g^{-1}) = 1$.\\
        Now, assume that $\tau_m(ag, g^{-1}, bg, g^{-1}) = 1$ for all $k_1 < m < j < k_2$. We will show that $\tau_j(ag, g^{-1}, bg, g^{-1}) = 1$. Following \eqref{eq: abg g^-1}, \eqref{eq: ag g^-1 bg g^-1}, and the fact that $\tau_i(ag, g^{-1}, bg, g^{-1}) = \tau_i(abg, g^{-1})$ for all $i = 1, 2, \dots, k_1$, as well as the inductive hypothesis, we have:
        \begin{align*}
            (abg)^{j} g^{-j} &= (ag)^{j} g^{-j} (bg)^{j} g^{-j} \\
            &= (ab)^{j} \tau_2(ag, g^{-1}, bg, g^{-1})^{\binom{j}{2}} \cdots \tau_{k_1}(ag, g^{-1}, bg, g^{-1})^{\binom{j}{k_1}} \\
            &\quad \cdot \tau_{k+1}(ag, g^{-1}, bg, g^{-1})^{\binom{j}{k_1 + 1}} \cdots \tau_{j-1}(ag, g^{-1}, bg, g^{-1})^{\binom{j}{j-1}} \tau_{j}(ag, g^{-1}, bg, g^{-1}) \\
            &= (ab)^{j} \tau_2(abg, g^{-1})^{\binom{j}{2}} \cdots \tau_{k_1}(abg, g^{-1})^{\binom{j}{k_1}} \\
            &\quad \cdot \tau_{k_1+1}(ag, g^{-1}, bg, g^{-1})^{\binom{j}{k_1 + 1}} \cdots \tau_{j-1}(ag, g^{-1}, bg, g^{-1})^{\binom{j}{j-1}} \tau_{j}(ag, g^{-1}, bg, g^{-1}) \\
            &= (abg)^{j} g^{-j} \cdot 1 \cdots 1 \cdot \tau_{j}(ag, g^{-1}, bg, g^{-1}) \\
            &= (abg)^{j} g^{-j} \tau_{j}(ag, g^{-1}, bg, g^{-1}).
        \end{align*}
        Therefore, we must have that $\tau_{j}(ag, g^{-1}, bg, g^{-1}) = 1$.

        Thus, by the principle of mathematical induction, $\tau_j(ag, g^{-1}, bg, g^{-1}) = 1$ for all $k_1 < j \leq k_2$.
	\end{proof}

    \begin{prop}\label{prop: aq^alpha q^-alpha bq^alpha q^-alpha = abq^alpha q^-alpha}
		Let $G$ be an $\NR$-group, and let $A$ be an abelian normal $\NR$-subgroup of $G$. Then, for any $a,b \in A$, $g \in G$ and $\alpha \in R$, $$(ag)^\alpha g^{-\alpha} (bg)^\alpha g^{-\alpha} = (abg)^\alpha g^{-\alpha}.$$
	\end{prop}
	\begin{proof}
       Let $a,b \in A$, $g \in G$ and let $\alpha \in R$. The Hall-Petresco Axiom (Definition \ref{def: NR-group} ($N5$)) yields,,
        \begin{eqnarray}
            (abg)^\alpha g^{-\alpha} &= (abgg^{-1})^\alpha \tau_2(abg, g^{-1})^{\binom{\alpha}{2}} \cdots \tau_{k_1}(abg, g^{-1})^{\binom{\alpha}{k_1}} \nonumber \\
            &= (ab)^\alpha \tau_2(abg, g^{-1})^{\binom{\alpha}{2}} \cdots \tau_{k_1}(abg, g^{-1})^{\binom{\alpha}{k_1}} \nonumber
        \end{eqnarray} and 
        \begin{eqnarray}
            (ag)^{\alpha}g^{-\alpha} (bg)^{\alpha} g^{-\alpha} &= (agg^{-1}bgg^{-1})^\alpha \tau_2(ag, g^{-1}, bg, g^{-1})^{\binom{\alpha}{2}} \cdots \tau_{k_2}(ag, g^{-1}, bg, g^{-1})^{\binom{\alpha}{k_2}} \nonumber \\
            &= (ab)^\alpha \tau_2(ag, g^{-1}, bg, g^{-1})^{\binom{\alpha}{2}} \cdots \tau_{k_2}(ag, g^{-1}, bg, g^{-1})^{\binom{\alpha}{k_2}} \nonumber
        \end{eqnarray}
        where $k_1$ and $k_2$ are the nilpotency classes of $\gen{abg, g^{-1}}$ and $\gen{ag, bg, g^{-1}}$, respectively. 
        By Lemma \ref{lem: tau_i(aq, q^-1, bq, q^-1) = tau_i(abq, q^-1)}, $\tau_i(ag, g^{-1}, bg, g^{-1}) = \tau_i(abg, g^{-1})$ for all $i = 2, \dots, k_1$, and $\tau_j(ag, g^{-1}, bg, g^{-1}) = 1$ for all $k_1 < j \leq k_2$.

        Therefore,
        \begin{align*}
            &(ag)^\alpha g^{-\alpha} (bg)^\alpha g^{-\alpha}\\
			&\quad= (ab)^\alpha \tau_2(ag, g^{-1}, bg, g^{-1})^{\binom{\alpha}{2}} \cdots \tau_{k_1}(ag, g^{-1}, bg, g^{-1})^{\binom{\alpha}{k_1}} \\
            &\quad \quad \cdots \tau_{k_1+1}(ag, g^{-1}, bg, g^{-1})^{\binom{\alpha}{k_1 + 1}} \cdots \tau_{k_2}(ag, g^{-1}, bg, g^{-1})^{\binom{\alpha}{k_2}} \\
            &\quad= (ab)^\alpha \tau_2(abg, g^{-1})^{\binom{\alpha}{2}} \cdots \tau_{k_1}(abg, g^{-1})^{\binom{\alpha}{k_1}} \cdot 1 \cdots 1 \\
            &\quad= (abg)^\alpha g^{-\alpha}.
        \end{align*}

        Thus $(ag)^\alpha g^{-\alpha} (bg)^\alpha g^{-\alpha} = (abg)^\alpha g^{-\alpha}$.
	\end{proof}

    \subsection{Inner Semi-$\NR$-Direct Products of $\NR$-groups}\label{subsec: inner semi-R-direct products of NR-groups} 
	
	In this section, we construct the inner semi-$\NR$-direct product for an $\NR$-group $G$ with respect to an abelian normal $\NR$-subgroup $A$ and an $\NR$-subgroup $Q$ of $G$. The inner semi-$\NR$-direct product generalizes the inner semi-direct product for ordinary groups, with particular attention to the $R$-exponentiation operation.

    \begin{theorem}[Inner Semi-$\NR$-Direct Product]\label{thm: inner semi-R-direct product}
		Let $G$ be an $\NR$-group, $A$ an abelian normal $\NR$-subgroup of $G$, and $Q$ an $\NR$-subgroup of $G$. The inner semi-$\NR$-direct product of $A$ and $Q$, denoted by $A \rtimes^R Q$, is an $\NR$-group defined as the set $\{(a,q) : a \in A, q \in Q\}$ with:
		\begin{enumerate}
			 \item[$(a)$] the group operation $(a,q)(b,r) = (a q b q^{-1}, q r)$, and
			\item[$(b)$] $R$-exponentiation given by $(a,q)^\alpha = ((aq)^\alpha q^{-\alpha}, q^{\alpha})$.
		\end{enumerate}
	\end{theorem}
	\begin{proof}
		Consider the set $A \rtimes^R Q = \{(a,q) : a \in A, q \in Q\}$. It well known that $A \rtimes^R Q$ is a group. Furthermore, nilpotency of $A \rtimes^R Q$ follows from the surjective homomorphism from $AQ$ to $A \rtimes^R Q$ and the fact that $AQ$ is nilpotent.\\

		It remains to show that $A \rtimes^R Q$ is closed under $R$-exponentiation and satisfies the five $R$-exponentiation axioms of Definition \ref{def: NR-group}.\\
		
		By Proposition \ref{prop: (aq)^alpha q^-alpha in A}, we have $(aq)^\alpha q^{-\alpha} \in A$. Furthermore, $q^\alpha \in Q$ since $Q$ is an $\NR$-subgroup, so $(a,q)^\alpha = ((aq)^\alpha q^{-\alpha}, q^{\alpha}) \in A \rtimes^R Q$. Thus, $A \rtimes^R Q$ is closed under $R$-exponentiation.

		Also $(a,q)^{1} = \left( (aq)^{1}q^{-1}, q^1 \right) = \left(aqq^{-1}, q\right) = (a, q)$. Thus, Axiom $(N1)$ of Definition~\ref{def: NR-group} holds.

		For any $\alpha, \beta \in R$,  
		We have \begin{align*}
		\left[(a, q)^\alpha\right]^\beta &= \left((aq)^\alpha q^{-\alpha}, q^\alpha\right)^\beta\\
		&= \left(((aq)^\alpha q^{-\alpha} q^\alpha)^\beta (q^\alpha)^{-\beta}, (q^\alpha)^\beta\right)\\
		&= \left(((aq)^\alpha)^\beta q^{-\alpha\beta}, q^{\alpha\beta}\right)
		= \left((aq)^{\alpha\beta} q^{-\alpha\beta}, q^{\alpha\beta}\right)
		= (a, q)^{\alpha\beta}.
		\end{align*} Therefore axioms $(N2)$ of Definition~\ref{def: NR-group} holds.

		Next, \begin{align*}(a,q)^\alpha (a,q)^\beta  &= \left((aq)^{\alpha}  q^{-\alpha }, q^\alpha\right) \left((aq)^{\beta} q^{-\beta }, q^\beta \right)\\
			&= \left(((aq)^{\alpha}  q^{-\alpha}) q^{\alpha} ((aq)^{\beta}q^{-\beta }) q^{-\alpha} , q^{\alpha}q^{\beta} \right)\\
			&= \left((aq)^{\alpha}  q^{-\alpha } q^{\alpha} (aq)^{\beta} q^{-\beta } q^{-\alpha} , q^{\alpha + \beta} \right)\\
			&= \left((aq)^{\alpha} (aq)^{\beta}  q^{-\beta -\alpha} , q^{\alpha + \beta} \right)\\
			&= \left((aq)^{\alpha + \beta}  q^{- (\alpha + \beta )} , q^{\alpha + \beta} \right)
			= \left(a, q\right)^{\alpha + \beta}.\end{align*} Therefore, Axiom $(N3)$ of Definition \ref{def: NR-group} holds.
	
		Also, we have:
		\begin{align*}
			(b,r)^{-1} (a,q)^\alpha (b,r) &= (r^{-1} b^{-1} r, r^{-1})((aq)^\alpha q^{-\alpha}, q^\alpha) (b,r)\\
			&= (r^{-1} b^{-1} r r^{-1} (aq)^\alpha q^{-\alpha} r, r^{-1} q^\alpha)(b,r)\\
			&= (r^{-1} b^{-1} (aq)^\alpha q^{-\alpha} r, r^{-1} q^\alpha)(b,r)\\
			&= (r^{-1} b^{-1} (aq)^\alpha q^{-\alpha} r r^{-1} q^\alpha b (r^{-1} q^\alpha)^{-1} , r^{-1} q^\alpha r)\\
			&= (r^{-1} b^{-1} (aq)^\alpha b  q^{-\alpha} r, (r^{-1} q r)^\alpha )\\
			&= ((br)^{-1} (aq)^\alpha b r r^{-1} q^{-\alpha} r, (r^{-1} q r)^\alpha )\\
			&= (((br)^{-1} (aq)b r)^\alpha (r^{-1} q r)^{-\alpha}, (r^{-1} q r)^\alpha )\\
			&= (((br)^{-1} aq b q^{-1}r r^{-1}q r)^\alpha (r^{-1} q r)^{-\alpha}, (r^{-1} q r)^\alpha )\\
			&= ((br)^{-1} aq b q^{-1}r, r^{-1}q r)^\alpha\\
			&= ((br)^{-1} r r^{-1}  a r r^{-1} q b q^{-1}r, r^{-1}q r)^\alpha\\
			&= ((br)^{-1} r r^{-1} a r (r^{-1} q) b (r^{-1}q)^{-1}, r^{-1}q r)^\alpha\\
			&= [  (  (br)^{-1} r r^{-1} a r, r^{-1}q)(b,r)]^\alpha\\
			&= [(  (br)^{-1} r, r^{-1})(a,q)(b,r)]^\alpha\\
			&= [(b,r)^{-1} (a,q) (b,r)]^\alpha  .
		\end{align*}

		Therefore, $(b,r)^{-1} (a,q)^\alpha (b,r) = \left[ (b,r)^{-1} (a,q)(b,r)\right]^{\alpha}$ and Axiom $(N4)$ of Definition \ref{def: NR-group} is satisfied.

		Lastly, let $(a_1, q_1), (a_2, q_2), \dots, (a_n, q_n) \in A \rtimes^R Q$. We claim that $\tau_i\left(\overline{(a,q)}\right) = \left(\tau_i(\overline{aq}) \tau_i(\overline{q})^{-1}, \tau_i(\overline{q}) \right)$ for all $i = 1,2, \cdots k$ where $k$ is the nilpotency class of $\gen{(a_1,q_1), \cdots, (a_n,q_n)}$. 
		First, for any $i = 1, 2, \dots, k$, we have note that we have: 
		\begin{align*}
			\left(\tau_i(\overline{aq}) \tau_i(\overline{q})^{-1}, \tau_i(\overline{q}) \right)^\beta &= \left( \left(\tau_i(\overline{aq}) \tau_i(\overline{q})^{-1} \tau_i(\overline{q})\right)^{\beta } \tau_i(\overline{q})^{-\beta}, \tau_i(\overline{q})^\beta  \right)\\
			&= \left( \left(\tau_i(\overline{aq})\right)^{\beta } \tau_i(\overline{q})^{-\beta}, \tau_i(\overline{q})^\beta  \right)\\
			&= \left( \tau_i(\overline{aq})^{\beta } \tau_i(\overline{q})^{-\beta}, \tau_i(\overline{q})^\beta  \right).
		\end{align*}

		Then, for $i = 1,2, \dots, k$ we have that:
		 \begin{align*}	
				& \tau_1\left(\overline{(a,q)}\right)^\alpha \tau_2\left(\overline{(a,q)}\right)^{\binom{\alpha}{2}} \cdots \tau_k\left(\overline{(a,q)}\right)^{\binom{\alpha}{k}} 	\\
				&\quad = \left(\tau_1(\overline{aq}) \tau_1(\overline{q})^{-1}, \tau_1(\overline{q}) \right)^\alpha \left(\tau_2(\overline{aq}) \tau_2(\overline{q})^{-1}, \tau_2(\overline{q}) \right)^{\binom{\alpha}{2}}\\
				&\quad\quad\quad\quad\cdots \left(\tau_k(\overline{aq}) \tau_k(\overline{q})^{-1}, \tau_k(\overline{q}) \right)^{\binom{\alpha}{k}}\\
				&\quad = \left( \tau_1(\overline{aq})^{\alpha} \tau_1(\overline{q})^{-\alpha}, \tau_1(\overline{q})^{\alpha} \right) \left( \tau_2(\overline{aq})^{\binom{\alpha}{2}} \tau_2(\overline{q})^{-\binom{\alpha}{2}}, \tau_2(\overline{q})^{\binom{\alpha}{2}} \right) \\
				&\quad\quad\quad\quad\cdots \left( \tau_k(\overline{aq})^{\binom{\alpha}{k}} \tau_k(\overline{q})^{-\binom{\alpha}{k}}, \tau_k(\overline{q})^{\binom{\alpha}{k}} \right)\\
				&\quad= \left( \tau_1(\overline{aq})^{\alpha} \tau_1(\overline{q})^{-\alpha} \tau_1(\overline{q})^{\alpha} \tau_2(\overline{aq})^{\binom{\alpha}{2}} \tau_2(\overline{q})^{-\binom{\alpha}{2}} \tau_1(\overline{q})^{-\alpha}, \tau_1(\overline{q})^{\alpha}   \tau_2(\overline{q})^{\binom{\alpha}{2}} \right)\\
				&\quad\quad\quad\quad  \cdots \left( \tau_k(\overline{aq})^{\binom{\alpha}{k}} \tau_k(\overline{q})^{-\binom{\alpha}{k}}, \tau_k(\overline{q})^{\binom{\alpha}{k}} \right)\\
				&\quad= \left( \tau_1(\overline{aq})^{\alpha}  \tau_2(\overline{aq})^{\binom{\alpha}{2}} \tau_2(\overline{q})^{-\binom{\alpha}{2}} \tau_1(\overline{q})^{-\alpha}, \tau_1(\overline{q})^{\alpha}   \tau_2(\overline{q})^{\binom{\alpha}{2}} \right)\\
				&\quad\quad\quad\quad\cdots \left( \tau_k(\overline{aq})^{\binom{\alpha}{k}} \tau_k(\overline{q})^{-\binom{\alpha}{k}}, \tau_k(\overline{q})^{\binom{\alpha}{k}} \right)\\
				&\quad= \left( \tau_1(\overline{aq})^{\alpha}  \tau_2(\overline{aq})^{\binom{\alpha}{2}} \cdots \tau_k(\overline{aq})^{\binom{\alpha}{k}} \tau_k(\overline{q})^{-\binom{\alpha}{k}} \cdots \tau_2(\overline{q})^{-\binom{\alpha}{2}} \tau_1(\overline{q})^{-\alpha}, \tau_1(\overline{q})^{\alpha}   \tau_2(\overline{q})^{\binom{\alpha}{2}} \cdots \tau_k(\overline{q})^{\binom{\alpha}{k}} \right)\\
				&\quad= \left( \left(\tau_1(\overline{aq})^{\alpha}  \tau_2(\overline{aq})^{\binom{\alpha}{2}} \cdots \tau_k(\overline{aq})^{\binom{\alpha}{k}} \right) \left(\tau_k(\overline{q})^{-\binom{\alpha}{k}} \cdots \tau_2(\overline{q})^{-\binom{\alpha}{2}} \tau_1(\overline{q})^{-\alpha} \right), \tau_1(\overline{q})^{\alpha}   \tau_2(\overline{q})^{\binom{\alpha}{2}} \cdots \tau_k(\overline{q})^{\binom{\alpha}{k}} \right)\\
				&\quad= \left((a_1q_1)^\alpha (a_2q_2)^\alpha \cdots (a_n q_n)^\alpha q_n^{-\alpha} \cdots q_2^{-\alpha} q_1^{-\alpha}, q_1^\alpha q_2^{\alpha} \cdots q_n^{\alpha} \right)\\
				&  \hspace{6cm} \vdots\\
				&\quad=  \left((a_1q_1)^{\alpha }  (a_2q_2)^{\alpha } q_2^{-\alpha }q_1^{-\alpha} , q_1^{\alpha} q_2^{\alpha} \right) \cdots \left((a_nq_n)^{\alpha}  q_n^{-\alpha }, q_n^{\alpha} \right)\\
				&\quad=  \left((a_1q_1)^{\alpha }  q_1^{-\alpha } q_1^{\alpha} (a_2q_2)^{\alpha } q_2^{-\alpha }q_1^{-\alpha} , q_1^{\alpha} q_2^{\alpha} \right) \cdots \left((a_nq_n)^{\alpha}  q_n^{-\alpha }, q_n^{\alpha} \right)\\
				&\quad=  \left((a_1q_1)^{\alpha }  q_1^{-\alpha }, q_1^{\alpha} \right) \left((a_2q_2)^{\alpha } q_2^{-\alpha }, q_2^{\alpha} \right) \cdots \left((a_nq_n)^{\alpha}  q_n^{-\alpha }, q_n^{\alpha} \right)\\
				&\quad= (a_1, q_1)^{\alpha} (a_2, q_2)^{\alpha} \cdots (a_n, q_n)^{\alpha}.
			\end{align*}
			Therefore $(N5)$ of Definition \ref{def: NR-group} holds and $A \rtimes^R Q$ is an $\NR$-group.
	\end{proof}

    Lastly, we show that the inner semi-$\NR$-direct product of an $\NR$-group $G$ with respect to a normal $\NR$-subgroup $A$ and an $\NR$-subgroup $Q$ is isomorphic to the group $G$ itself under certain conditions.

	\begin{cor}
		Let $G$ be an $\NR$-group, $A$ a normal $\NR$-subgroup of $G$, and $Q$ an $\NR$-subgroup of $G$. If $G = AQ$ and $A \cap Q = \{1\}$, then $G \cong_R A \rtimes^R Q$.
	\end{cor}
	\begin{proof}
		For any $g \in G$, there exists a unique $a \in A$ and $q \in Q$ such that $g = aq$.

		Define $\varphi: G \to A \rtimes^R Q$ by $\varphi(g) = (a, q)$ for $g = aq$. We will show that $\varphi$ is an $\NR$-isomorphism.

		First, let $g, h \in G$ with $g = aq$ and $h = br$ for some $a, b \in A$ and $q, r \in Q$. Then,
		\[
		\varphi(gh) = \varphi(aqbr) = \varphi(aqbq^{-1}qr) = (aqbq^{-1}, qr) = (a, q)(b, r) = \varphi(g)\varphi(h).
		\]
		Therefore, $\varphi$ is a group homomorphism.

		Let $\alpha \in R$.
		By Proposition~\ref{prop: (aq)^alpha q^-alpha in A}, $(aq)^\alpha q^{-\alpha} \in A$. Then,
		\[
		\varphi(g^\alpha) = \varphi((aq)^\alpha) = \varphi((aq)^\alpha q^{-\alpha} q^{\alpha}) = ((aq)^\alpha q^{-\alpha}, q^{\alpha}) = (a, q)^\alpha.
		\]
		Therefore, $\varphi$ is an $\NR$-homomorphism.

		Finally, we show that $\varphi$ is a bijection. If $g = h$, then $g = aq$ and $h = br$ imply $a = b$ and $q = r$ by uniqueness, so $\varphi(g) = \varphi(h)$. If $\varphi(g) = \varphi(h)$, then $(a, q) = (b, r)$, so $g = aq = br = h$. Therefore, $\varphi$ is injective and well defined.

		For any $(a', q') \in A \rtimes^R Q$, there exists $g' = a'q' \in G$ such that $\varphi(g') = (a', q')$, so $\varphi$ is surjective.

		Thus, $\varphi$ is a bijection, and $G$ is $\NR$-isomorphic to $A \rtimes^R Q$.
	\end{proof}

\section{External Semi-$\NR$-Direct Product}

\section{External Semi-$R$-Direct Products of $\NR$-groups}\label{sec: external semi-R-direct products}

    The next step in our study to fully generalize the semi-direct product is to define the external semi-$\NR$-direct product of an $\NR$-group $Q$ with respect to an abelian $\NR$-group $A$. In the classical case, it suffices to have a homomorphism $\varphi: Q \to \operatorname{Aut}(A)$. However, this is not adequate for the $\NR$-case, as it does not account for the $R$-exponentiation operation. Therefore, we require $\varphi$ to be a group nilpotent action, together with a homomorphism $\theta_{\varphi}: Q \times R \to \operatorname{Aut}_R(A)$, which encodes the $R$-exponentiation operation. This is defined in Section~\ref{subsec: Q R-act on A}. In Section~\ref{subsec: external semi-R-direct product}, we define the external semi-$R$-direct product of an abelian $\NR$-group $A$ and a $\NR$-group $Q$ with respect to an $R$-action $(\varphi, \theta_{\varphi})$.

    \subsection{$Q$ $R$-acts on $A$}\label{subsec: Q R-act on A}

    \begin{definition}[$R$-Action]\label{def: Q R-act on A}
		Let $A$ be an abelian $\NR$-group and let $Q$ be an $\NR$-group. An $R$-action of $Q$ on $A$ is a pair $(\varphi, \theta_{\varphi})$, where $\varphi: Q \to \operatorname{Aut}_R(A)$ is a group homomorphism and $\theta_{\varphi}: Q \times R \to \operatorname{Aut}_R(A)$ is an associated map to the group homomorphism $\varphi$, such that the following hold for all $q, r \in Q$, $a, b \in A$, and $\alpha, \beta \in R$:
		\begin{enumerate}[label=(A\arabic*)]
			\item \label{R-action: nilpotency} $\varphi$ acts nilpotently,
			\item \label{R-action: v(q,1)(a) = a} $\theta_\varphi(q,1)(a) = a$,
			\item \label{R-action: v(q,0)(a) = 0} $\theta_\varphi(q,0)(a) = 0$,
			\item \label{R-action: v(1,alpha)(a) = a^alpha} $\theta_\varphi(1, \alpha)(a) = a^\alpha$,
			\item \label{R-action: v(q, alpha + beta)(a)} $\theta_{\varphi}(q, \alpha + \beta)(a) = \theta_{\varphi}(q,\alpha)(a) + \varphi(q^\alpha)\big(\theta_{\varphi}(q, \beta)(a)\big)$,
			\item \label{R-action: v(q, alpha beta)(a)} $\theta_\varphi(q, \alpha\beta)(a) = \theta_\varphi(q^\alpha, \beta)\big(\theta_\varphi(q, \alpha)(a)\big)$,
			\item \label{R-action: conjugates properties } $\theta_\varphi(r^{-1}qr,\alpha)\big(\theta_\varphi(r,-1)(b) + \varphi(r^{-1})(a) + \varphi(r^{-1}q)(b)\big) = \theta_\varphi(r, -1)(b) + \varphi(r^{-1})\big(\theta_\varphi(q, \alpha)(a)\big) + \varphi(r^{-1}q^{\alpha})(b)$,
			\item \label{R-action: Hall-Petersco } For any $q_1, \dots, q_n \in Q$ and $a_1, \dots, a_n \in A$, there exist elements $\tau_j(\overline{a}, \overline{q}, \varphi)$ for all $j = 1, \dots, k$, such that
			\begin{multline*}
				\qquad \sum_{j = 1}^{n} \varphi(q_1^\alpha \cdots q_{j-1}^\alpha)\big(\theta_\varphi(q_j, \alpha)(a_j)\big)
				\\
				= \sum_{j = 1}^k \varphi\left(\tau_1(\overline{q})^\alpha \cdots \tau_{j-1}(\overline{q})^{\binom{\alpha}{j-1}}\right)\left(\theta_\varphi\left(\tau_j(\overline{q}), \binom{\alpha}{j}\right)\big(\tau_j(\overline{a}, \overline{q}, \varphi)\big)\right)
			\end{multline*}
			where $\overline{a} = (a_1, \dots, a_n)$, $\overline{q} = (q_1, \dots, q_n)$, and $k$ is the nilpotency class of $\langle q_1, \dots, q_n \rangle$.
		\end{enumerate}
		We say that $Q$ $R$-acts on $A$ by $\varphi$, with $\theta_{\varphi}$ being the associated $R$-action.
	\end{definition}

    The axioms in Definition~\ref{def: Q R-act on A} ensure that the $R$-action is compatible with the group structure of $A$ and the nilpotent structure of $Q$, guaranteeing that $R$-exponentiation is well-defined and interacts consistently with group operations. The following result establishes a useful identity.

    \begin{prop}\label{prop: theta(q,-1)(a) = phi(q^-1)(-a)}
        Let $A$ be an abelian $\NR$-group abd let $Q$ be an $\NR$-group such that $Q$ $R$-acts on $A$ via $\varphi: Q \to \operatorname{Aut}_R(A)$ with associated $R$-action $\theta_{\varphi}: Q \times R \to \operatorname{Aut}_R(A)$.

        Then, for all $a \in A$ and $q \in Q$, we have $$\theta_\varphi(q, -1)(a) = \varphi\big(q^{-1}\big)(-a).$$
	\end{prop}
    \begin{proof}
		Setting $\alpha = -1$ and $\beta = 1$ in Axiom~\ref{R-action: v(q, alpha + beta)(a)} of Definition~\ref{def: Q R-act on A} and using axioms~\ref{R-action: v(q, alpha + beta)(a)} and~\ref{R-action: v(q,1)(a) = a}, we have:
		\begin{align*}
			0 &= \theta_\varphi(q,0)(a) &&\text{(by Definition~\ref{def: Q R-act on A}~\ref{R-action: v(q,0)(a) = 0})}\\
			&= \theta_\varphi(q,-1 + 1)(a) \\
			&= \theta_\varphi(q, -1)(a) + \varphi(q^{-1})(\theta_\varphi(q, 1)(a)) &&\text{(by Definition~\ref{def: Q R-act on A}~\ref{R-action: v(q, alpha + beta)(a)})}\\
			&= \theta_\varphi(q, -1)(a) + \varphi(q^{-1})(a). &&\text{(by Definition~\ref{def: Q R-act on A}~\ref{R-action: v(q,1)(a) = a})}
		\end{align*}
		Since $\varphi(q^{-1})$ is a homomorphism, we have $\theta_\varphi(q, -1)(a) = -\varphi(q^{-1})(a) = \varphi(q^{-1})(-a)$.
	\end{proof}

    \subsection{External Semi-$\NR$-Direct Product}\label{subsec: external semi-R-direct product}

   Now, we give a construction of the external semi-$\NR$-direct product of an abelian $\NR$-group $A$ and an $\NR$-group $Q$ with respect to an $R$-action $(\varphi, \theta_{\varphi})$.

    \begin{theorem}[External Semi-$\NR$-Direct Product]\label{thm: external semi-R-direct product}
		 Let $A$ be an abelian $\NR$-group and let $Q$ be an $\NR$-group such that $Q$ $R$-acts on $A$ via $\varphi: Q \to \operatorname{Aut}_R(A)$ with associated $R$-action $\theta_{\varphi}: Q \times R \to \operatorname{Aut}_R(A)$.

		The external semi-$\NR$-direct product of $A$ and $Q$, denoted by $A \rtimes^R_{\varphi, \theta_{\varphi}} Q$, is the $\NR$-group defined as the set $\{(a, q) : a \in A,\, q \in Q\}$ with:
		\begin{enumerate}
			\item[$(a)$] a group operation $(a, q)(b, r) = (a + \varphi(q)(b),\, q r)$, and
			\item[$(b)$] $R$-exponentiation given by $(a, q)^\alpha = (\theta_{\varphi}(q, \alpha)(a),\, q^{\alpha})$.
		\end{enumerate}
	\end{theorem}
    \begin{proof}
         Consider the set $A \rtimes^R_{\varphi, \theta_{\varphi}} Q = \{(a, q) : a \in A,\, q \in Q\}$ with the group operation defined by $(a, q)(b, r) = (a + \varphi(q)(b),\, q r)$ and $R$-exponentiation given by $(a, q)^\alpha = (\theta_{\varphi}(q, \alpha)(a),\, q^{\alpha})$. We show that $A \rtimes^R_{\varphi, \theta_{\varphi}} Q$ is a nilpotent group that satisfies the five $R$-exponentiation axioms of Definition \ref{def: NR-group}.
		
		We begin by showing that $A \rtimes^R_{\varphi, \theta_{\varphi}} Q$ is a group. Let $(a, q), (b, r), (c, s) \in A \rtimes^R_{\varphi, \theta_{\varphi}} Q$. Since, $\varphi: Q \to \operatorname{Aut}_R(A)$, then $\varphi(q)(b) \in A$ for all $b \in A$ and $q \in Q$. Therefore, $a + \varphi(q)(b) \in A$ and $qr \in Q$. So $(a, q)(b, r) = (a + \varphi(q)(b),\, q r) \in A \rtimes^R_{\varphi, \theta_{\varphi}} Q$ and is closed under the group operation.  
		
		Associativity follows from:
		\begin{align*}
			\left[(a,q) (b,r) \right] (c,s) &= \left( a + \varphi(q)(b), q r \right) (c,s)\\
			&= \left( a + \varphi(q)(b) + \varphi(qr)(c), q r s \right)\\
			&= \left( a + \varphi(q)(b) + \varphi(q)(\varphi(r)(c)), q (r s) \right) \\
			&= \left( a + \varphi(q)(b+ \varphi(r)(c) ), q (r s) \right)\\
			&= (a,q) \left( b + \varphi(r)(c), r s \right)\\
			&= (a,q) \left[ (b,r)(c,s) \right].
		\end{align*}

		The identity element is $(0,1)$. We have $(a,q)(0,1) = (a + \varphi(1)(0), q \cdot 1) = (a + 0, q) = (a, q)$ and $(0,1)(a,q) = (0 + \varphi(1)(a), 1 \cdot q) = (a, q)$.

		The inverse of $(a, q)$ is $(\varphi(q^{-1})(-a), q^{-1})$. We have
		\begin{align*}
			(a, q)(\varphi(q^{-1})(-a), q^{-1}) &= (a + \varphi(q)(\varphi(q^{-1})(-a)), qq^{-1})\\
			 &= (a + \varphi(qq^{-1})(-a), 1)\\
			 &= (a + \varphi(1)(-a), 1)\\
			 &= (0, 1).
		\end{align*}
		Similarly,
		\begin{align*}
			(\varphi(q^{-1})(-a), q^{-1})(a, q) &= (\varphi(q^{-1})(-a) + \varphi(q^{-1})(a), q^{-1}q)\\
			&= (\varphi(q^{-1})(a - a), 1)\\
			&= (\varphi(q^{-1})(0), 1) \\
			&= (0, 1).	
		\end{align*}

		By Proposition~\ref{prop: theta(q,-1)(a) = phi(q^-1)(-a)}, $\theta_\varphi(q, -1)(a) = \varphi(q^{-1})(-a)$, so $(a, q)^{-1} = (\theta_\varphi(q, -1)(a), q^{-1})$.

		Therefore, $A \rtimes^R_{\varphi, \theta_{\varphi}} Q$ is a group.	

		By Definition~\ref{def: Q R-act on A}\ref{R-action: nilpotency}, $\varphi$ acts nilpotently on $A$ and $Q$ is nilpotent, so, by Theorem~\ref{cor: nilpotent external semi-direct product}, $A \rtimes^R_{\varphi, \theta_{\varphi}} Q$ is nilpotent.
		
		It remains to show that $A \rtimes^R_{\varphi, \theta_{\varphi}} Q$ satisfies the five $R$-exponentiation axioms of Definition \ref{def: NR-group}.

		By Definition~\ref{def: Q R-act on A}~\ref{R-action: v(q,0)(a) = 0},  $(a,q)^{1} = \left( \theta_{\varphi}(q, 1)(a), q^{1} \right) = \left( a, q \right)$, so Axiom $(N1)$ of Definition \ref{def: NR-group} holds.

		Let $\alpha, \beta \in R$.
		\begin{align*}
			(a,q)^\alpha (a,q)^\beta  &= \left( \theta_{\varphi}(q, \alpha)(a), q^{\alpha} \right) \left( \theta_{\varphi}(q, \beta)(a), q^{\beta} \right)\\
			&= \left( \theta_{\varphi}(q, \alpha)(a) + \varphi(q^{\alpha})(\theta_{\varphi}(q, \beta)(a)), q^{\alpha} q^{\beta} \right)\\
			&= \left( \theta_{\varphi}(q, \alpha + \beta)(a), q^{\alpha + \beta} \right) &\text{(by Definition \ref{def: Q R-act on A}~\ref{R-action: v(q, alpha + beta)(a)})}\\
			&= \left(a,q \right)^{\alpha + \beta}.
		\intertext{Therefore, Axiom $(N2)$ of Definition \ref{def: NR-group} holds. Also, }
			\left((a,q)^\alpha\right)^\beta &= \left( \theta_{\varphi}(q, \alpha)(a), q^{\alpha} \right)^\beta\\
			&= \left( \theta_{\varphi}(q^\alpha, \beta)(\theta_{\varphi}(q, \alpha)(a), (q^\alpha)^\beta) \right)\\
			&= \left(\theta_\varphi(q, \alpha\beta)(a), q^{\alpha \beta} \right)  &\text{(by Definition \ref{def: Q R-act on A}~\ref{R-action: v(q, alpha beta)(a)})}\\
			&= (a,q)^{\alpha \beta}.
		\end{align*}
		Therefore, Axiom $(N3)$ of Definition \ref{def: NR-group} holds.

		Next, we show that Axiom $(N4)$ of Definition \ref{def: NR-group} holds.
		\begin{align*}
			&\left[ (b,r)^{-1}(a,q)(b,r) \right]^\alpha \\
			&\quad= \left[  (\theta_{\varphi}(r,-1)(b), r^{-1})(a,q)(b,r)\right]^\alpha\\
			&\quad=  \left[(\theta_{\varphi}(r,-1)(b) + \varphi(r^{-1})(a), r^{-1}q)(b,r)\right]^\alpha\\
			&\quad= \left[ (\theta_{\varphi}(r,-1)(b) + \varphi(r^{-1})(a) + \varphi(r^{-1}q)(b), r^{-1}qr)\right]^\alpha\\
			&\quad= ( \theta_\varphi(r^{-1}qr, \alpha)(\theta_{\varphi}(r,-1)(b) + \varphi(r^{-1})(a) + \varphi(r^{-1}q^{\alpha})(b)), (r^{-1}qr)^\alpha ) &  \\
			&\quad= (\theta_\varphi(r, -1)(b) + \varphi(r^{-1})(\theta_\varphi(q, \alpha)(a)) + \varphi(r^{-1}q^{\alpha})(b), r^{-1}q^\alpha r) &\omit\hfill{($\star$)}\\
			&\quad= (\theta_\varphi(r, -1)(b) + \varphi(r^{-1})(\theta_\varphi(q, \alpha)(a)), r^{-1}q^\alpha) (b,r) \\
			&\quad= (\theta_\varphi(r, -1)(b), r^{-1}) (\theta_\varphi(q, \alpha)(a), q^\alpha) (b,r)\\
			&\quad= (b,r)^{-1} (a,q)^\alpha (b,r)
		\end{align*}
		where $(\star)$ follows from Definition~\ref{def: Q R-act on A}~\ref{R-action: conjugates properties }. 

		Lastly, for any $(a_1, q_1), (a_2, q_2), \ldots, (a_n, q_n) \in A \rtimes^R_{\varphi, \theta_{\varphi}} Q$, we claim that $\tau_i(\overline{(a,q)}) = \left( \tau_1(\overline{a}, \overline{q}, \varphi), \tau_1(\overline{q})\right)$. Now,
		\begin{align*}
            &\left(a_1,q_1\right)^\alpha \left(a_2,q_2\right)^\alpha \cdots \left(a_n,q_n\right)^\alpha\\
             &\quad= \left( \theta_{\varphi}(q_1, \alpha)(a_1), q_1^{\alpha} \right) \left( \theta_{\varphi}(q_2, \alpha)(a_2), q_2^{\alpha} \right) \cdots \left( \theta_{\varphi}(q_n, \alpha)(a_n), q_n^{\alpha} \right)\\
            &\quad= \left( \theta_{\varphi}(q_1, \alpha)(a_1) + \varphi(q_1^{\alpha})(\theta_{\varphi}(q_2, \alpha)(a_2)), q_1^{\alpha} q_2^{\alpha} \right) \cdots \left( \theta_{\varphi}(q_n, \alpha)(a_n), q_n^{\alpha} \right)\\
            &\quad= \big( \theta_{\varphi}(q_1, \alpha)(a_1) + \varphi(q_1^{\alpha})(\theta_{\varphi}(q_2, \alpha)(a_2)) + \cdots\\
            &\quad \quad\cdots + \varphi(q_1^{\alpha} \cdots q_{n-1}^{\alpha})(\theta_{\varphi}(q_n, \alpha)(a_n)), q_1^{\alpha} q_2^{\alpha} \cdots q_n^{\alpha} \big)\\
            &\quad= \left(\sum_{j = 1}^{n} \varphi(q_1^\alpha \cdots q_{j-1}^\alpha)(\theta_\varphi(q_i), \alpha)(a_i),  q_1^{\alpha} q_2^{\alpha} \cdots q_n^{\alpha} \right) &\\
            &\quad= \left( \sum_{j = 1}^k \varphi\left(\tau_1(\overline{q})^\alpha \cdots \tau_{j-1}(\overline{q})^{\binom{\alpha}{j-1}} \right)\left(\theta_\varphi(\tau_j(\overline{q}), \textstyle\binom{\alpha}{j})(\tau_j(\overline{a}, \overline{q}, \varphi)) \right), \tau_1(\overline{q})^\alpha \cdots \tau_{k}(\overline{q})^{\binom{\alpha}{k}}\right) &&\omit\hfill{($\star \star$)}\\
            &\quad= \left(\theta_\varphi(\tau_1(\overline{q}), \alpha)(\tau_1(\overline{a}, \overline{q}, \varphi)) + \varphi(\tau_1(\overline{q}))(\theta_\varphi(\tau_2(\overline{q}),\textstyle\binom{\alpha}{2})(\tau_2(\overline{a}, \overline{q}, \varphi))) , \tau_1(\overline{q})^\alpha \tau_2(\overline{q})^{\binom{\alpha}{2}}\right) \cdots\\
            &\quad \quad \cdots \left(\theta_\varphi(\tau_k(\overline{q}), \textstyle\binom{\alpha}{k})(\tau_k(\overline{a}, \overline{q}, \varphi)), \tau_k(\overline{q})^{\binom{\alpha}{k}} \right)\\
            &\quad= \left(\theta_\varphi(\tau_1(\overline{q}), \alpha)(\tau_1(\overline{a}, \overline{q}, \varphi)), \tau_1(\overline{q})^\alpha \right) \left(\theta_\varphi(\tau_2(\overline{q}),\textstyle\binom{\alpha}{2})(\tau_2(\overline{a}, \overline{q}, \varphi)), \tau_2(\overline{q})^{\binom{\alpha}{2}}\right) \cdots\\
            &\quad \quad \cdots \left(\theta_\varphi(\tau_k(\overline{q}), \textstyle\binom{\alpha}{k})(\tau_k(\overline{a}, \overline{q}, \varphi)), \tau_k(\overline{q})^{\binom{\alpha}{k}} \right)\\
            &\quad= \left( \tau_1(\overline{a}, \overline{q}, \varphi), \tau_1(\overline{q})\right)^\alpha \left(\tau_2(\overline{a}, \overline{q}, \varphi), \tau_2(\overline{q})\right)^{\binom{\alpha}{2}} \cdots \left( \tau_k(\overline{a}, \overline{q}, \varphi), \tau_k(\overline{q})\right)^{\binom{\alpha}{k}}\\
            &\quad= \tau_1\left(\overline{(a,q)}\right)^\alpha \tau_2\left(\overline{(a,q)}\right)^{\binom{\alpha}{2}} \cdots \tau_k\left(\overline{(a,q)}\right)^{\binom{\alpha}{k}}
		\end{align*}
		where $(\star \star)$ follows from Definition \ref{def: Q R-act on A}~\ref{R-action: Hall-Petersco }. Therefore, Axiom $(N5)$ of Definition \ref{def: NR-group} holds.

		Therefore, $A \rtimes^R_{\varphi, \theta_{\varphi}} Q$ is a $\NR$-group.
    \end{proof}

	\section{Examples}

	Lastly, we provide some examples of external semi-$\NR$-direct products of $\NR$-groups. In particular, we show that the external semi-$\NR$-direct product of an abelian $\NR$-group $A$ and an $\NR$-group $Q$ is abelian if and only if the $R$-action $(\varphi, \theta_{\varphi})$ of $Q$ on $A$ is trivial. Furthermore, we mention the dihedral $\Z_{(2)}$-powered group constructed as the external semi-$\Z_{(2)}$-direct product of the cyclic $\Z_{(2)}$-powered groups $C_8$ and $C_2$.

	\begin{definition}[Trivial $R$-Action]
		Let $A$ be an abelian $\NR$-group and let $Q$ be an $\NR$-group. We say that the $R$-action $(\varphi, \theta_{\varphi})$ of $Q$ on $A$ is trivial if $\varphi(q)(a) = a$ and $\theta_{\varphi}(q, \alpha)(a) = a^\alpha$ for all $q \in Q$, $a \in A$, and $\alpha \in R$.
	\end{definition}
	\begin{prop}\label{prop: trivial R-action implies direct product}
		Let $A$ be an abelian $\NR$-group and let $Q$ be an $\NR$-group. If the $R$-action $(\varphi, \theta_{\varphi})$ of $Q$ on $A$ is trivial, then $A \rtimes^R_{\varphi, \theta_{\varphi}} Q \cong_R A \times Q$.
	\end{prop}

	\begin{theorem}
		Let $A$ and $Q$ be abelian $\NR$-groups. Then, $A \rtimes^R_{\varphi, \theta_{\varphi}} Q$ is an abelian $\NR$-group if and only if $(\varphi, \theta_{\varphi})$ is the trivial $R$-action. 
	\end{theorem}
	\begin{proof}
		Assume that $A \rtimes^R_{\varphi, \theta_{\varphi}} Q$ is an abelian $\NR$-group. 

		For any $(a,q), (b,r) \in A \rtimes^R_{\varphi, \theta_{\varphi}} Q$, we have $$(a,q) + (b,r) = (b,r) + (a,q).$$

		By the definition of the group operation, we have $$(a + \varphi(q)(b), q + r) = (b + \varphi(r)(a), r +q).$$

		Thus, we require $a + \varphi(q)(b) = b + \varphi(r)(a)$ for all $a, b \in A$ and $q, r \in Q$. Setting $b = 0$ and $r = 1$, we have $\varphi(q)(a) = a$ for all $a \in A$ and $q \in Q$. 

		Since $A \rtimes_{\varphi,\theta_{\varphi}}^{R} Q$ is abelian, all 
		Hall--Petresco words of weight at least $2$ are trivial. Hence, Axiom (N5) 
		reduces to
		\[
		(xy)^\alpha = x^\alpha y^\alpha
		\]
		for all $x,y \in A \rtimes_{\varphi,\theta_{\varphi}}^{R} Q$ and 
		$\alpha \in R$.

		Now, for $a \in A$, $q \in Q$, and $\alpha \in R$, we have
		\[
		(a,q)=(a,1)(0,q).
		\]
		Therefore,
		\[
		\begin{aligned}
		(a,q)^\alpha
		&=\bigl((a,1)(0,q)\bigr)^\alpha\\
		&=(a,1)^\alpha(0,q)^\alpha\\
		&=\bigl(\theta_{\varphi}(1,\alpha)(a),1^\alpha\bigr)
		\bigl(\theta_{\varphi}(q,\alpha)(0),q^\alpha\bigr)\\
		&=(a^\alpha,1)(0,q^\alpha)\\
		&=(a^\alpha,q^\alpha),
		\end{aligned}
		\]
		where $\theta_{\varphi}(1,\alpha)(a)=a^\alpha$ and
		$\theta_{\varphi}(q,\alpha)(0)=0$.

		On the other hand, by the definition of $R$-exponentiation in
		$A \rtimes_{\varphi,\theta_{\varphi}}^{R} Q$,
		\[
		(a,q)^\alpha
		=
		\bigl(\theta_{\varphi}(q,\alpha)(a),q^\alpha\bigr).
		\]
		Thus,
		\[
		\bigl(\theta_{\varphi}(q,\alpha)(a),q^\alpha\bigr)
		=
		(a^\alpha,q^\alpha),
		\]
		and hence
		\[
		\theta_{\varphi}(q,\alpha)(a)=a^\alpha
		\]
		for all $a \in A$, $q \in Q$, and $\alpha \in R$. Therefore, together with
		\[
		\varphi(q)(a)=a,
		\]
		the $R$-action $(\varphi,\theta_{\varphi})$ is trivial.

		The converse follows from Proposition~\ref{prop: trivial R-action implies direct product}.
	\end{proof}

	We recall that $\Z_{(2)}$ is the is the subring of $\mathbb{Q}$ consisting of all rational numbers whose denominators are relatively prime to $2$.
	
	\begin{example}[The $\mathbb{Z}_{(2)}$-powered groups $C_2$ and $C_8$]
		Let $R = \mathbb{Z}_{(2)}$. If $C_{2^k} = \langle x \rangle$, then the $R$-powering is given by
		\[
			x^{m/n} = x^{m n^{-1} \bmod 2^k}, \qquad \frac{m}{n} \in \mathbb{Z}_{(2)},
		\]
		where $n$ is odd. In particular, both $C_2$ and $C_8$ are $\mathbb{Z}_{(2)}$-powered groups.
	\end{example}

	\begin{example}\label{Theorem: C8 semi-direct product with C2}
		Let $C_2 = \gen{y}$ and $C_8 = \gen{x}$ be the cyclic $\Z_{(2)}$-powered groups of order $2$ and $8$, respectively. Let $\varphi: C_2 \to \operatorname{Aut}_{\Z_{(2)}}(C_8)$ be the $\Z_{(2)}$-homomorphism defined by $\varphi(q)(a) = a^{-1}$ for all $q \in C_2$ and $a \in C_8$. The associative $\Z_{(2)}$-action $\theta_{\varphi}: C_2 \times \Z_{(2)} \to \operatorname{Aut}_{\Z_{(2)}}(C_8)$ is given, for any $a \in C_8$, $q \in C_2$ and $\alpha = \frac{u}{v} \in \Z_{(2)}$:
		\[
		\theta_{\varphi}(q, \alpha)(a) = \begin{cases}
			a^\alpha & \text{if } q = 1,\\
			a & \text{if } q \neq 1 \text{ and } u \text{ is odd},\\
			0 & \text{if } q \neq 1 \text{ and } u \text{ is even}.
		\end{cases}
		\]
		Then, the external semi-$\Z_{(2)}$-direct product $C_8 \rtimes_{\varphi, \theta_{\varphi}}^{\Z_{(2)}} C_2$ is a $\Z_{(2)}$-powered group.
	\end{example}

	\section{Conclusion}

	In this paper, we developed a framework for semi-direct products in the category of nilpotent $R$-powered groups. After recalling the necessary preliminaries on binomial rings, $\NR$-groups, and nilpotent actions, we established two main constructions.

	For the inner semi-$\NR$-direct product, we analyzed the exponentiation term $(ag)^\alpha g^{-\alpha}$ and proved the structural identities required for compatibility with Hall-Petresco exponentiation. This led to the construction of the inner semi-$\NR$-direct product which is again an $\NR$-group.

	For the external semi-$\NR$-direct product, we showed that the classical action $\varphi: Q \to \operatorname{Aut}(A)$ is not sufficient in the $\NR$ setting. Therefore, we introduced the notion of an $R$-action $(\varphi, \theta_\varphi)$ in Definition~\ref{def: Q R-act on A}, encoding compatibility with $R$-exponentiation. Using this notion, we establishe that $A \rtimes^R_{\varphi, \theta_\varphi} Q$ is an $\NR$-group.

	These results provide a foundation for further structural and classification questions on $\NR$-groups built from extensions. Natural directions for future work include the study of the criteria for uniqueness and equivalence of such decompositions. Also, one can do a further study on invariants, so as to distinguish non-isomorphic semi-$\NR$-direct products arising from different $R$-actions. This construction can be applied to localization and the study of the Mislin Genus of nilpotent $R$-powered groups.

	\section{Declaration}

	\textbf{Funding:} This work was financially supported by The University of the Witwatersrand Postgraduate Scholarship.

	\textbf{Conflict of Interest:} The authors declare that they have no conflict of interest.

\bibliographystyle{amsplain} 
\bibliography{bibliography}

\end{document}